\documentclass[11pt]{article}
\usepackage[margin=0.95in]{geometry}
\usepackage{amsmath,amssymb,amsthm,booktabs,array,tikz}
\newtheorem{theorem}{Theorem}
\usepackage[hidelinks]{hyperref}
\usepackage{microtype}
\usetikzlibrary{calc}
\definecolor{achf}{HTML}{2E7D32}\definecolor{achtext}{HTML}{1B5E20}\definecolor{achline}{HTML}{1B5E20}
\colorlet{refma}{black!70}
\title{Sa and Pa: The Only Exact Symmetry of the 22 Shrutis in Hindustani Music}
\author{Shubho Banerjee\\\small Professor Emeritus of Physics, Rhodes College}
\date{December 2026}
\begin{document}
\maketitle
\begin{abstract}
Shrutis are fine distinctions of pitch in Indian classical music, with a theoretical history of roughly two millennia.
We place the twenty-two shrutis of the conventional Hindustani system on a 48-step octave circle built from the pure fifth and major third.
The circle reveals a hidden order: the mirror that exchanges Sa (the tonic) and Pa (the perfect fifth) pairs every one of the twenty-two shrutis, and every pair is exact, with frequency product $3/2$ or $3$.
Sa and Pa are the two immovable notes of the tradition, and the mirror that exchanges them is the only one that holds the whole system.
We prove that a rational pitch collection can have at most one such exact mirror, and we check all 48 mirrors and 47 rotations of the grid: no other preserves the set.
The Sa--Pa mirror gives exact partners to all 22 shrutis; octave inversion (the Ma--Pa mirror) gives partners to 19, and the Sa--Ma mirror to 16: 100\%, 86\%, and 73\%. Every break is a missing partner or a Pythagorean comma.
This settles which symmetry the shruti system has: earlier writers proposed symmetries around Ma, the octave, Sa and Pa, or pairs of neighboring notes, but the system has exactly one exact symmetry, and it is the mirror that exchanges Sa and Pa.
\end{abstract}

\section{Introduction}
Place the twenty-two shrutis of Hindustani music on a circle, draw a line halfway between Sa and Pa, and fold the circle along it: every shruti lands exactly on another. This paper shows why, and proves that no other fold does the same.

The twenty-two \emph{shrutis}, or fine distinctions of pitch within an octave, occupy an important place in Indian classical music theory. They are described in Bharata's \emph{Natyashastra} (commonly dated to approximately 200 BCE--200 CE) and in Sharngadeva's thirteenth-century \emph{Sangita Ratnakara} \cite{Bharata1961,Shringy1978,Stephens2017}, giving the framework a documented history of roughly two millennia. The musical tradition has also been sustained through generations of teaching and performance, with much of its detail learned directly from teacher to student \cite[p.~518]{Thakur2015}. As Ranade explains, written notation has commonly provided a skeletal outline, leaving much of the musical elaboration to the performer \cite[pp.~3--4]{Ranade1981}.

This continuing process of teaching, listening, and performance may be viewed as a filter operating across generations, preserving and refining pitch distinctions valued for their musical and expressive roles.

Modern ratio tables give explicit numerical formulations of this longstanding framework. The twenty-two ratios in Table~\ref{tab:shruti48} are established in the published literature. Loy's \emph{Musimathics} lists exactly this set under the heading ``Hindustani 22-Sruti Scale'' and describes its entries as the ``intervals commonly given for the 22-sruti scale'' \cite[p.~79, Table~3.10]{Loy2006}. Thakur gives the same ratios and explicitly notes that the table already appears in several earlier texts \cite[pp.~515--516, 519]{Thakur2015}. The complete set is also reproduced by Kumaraswamy and Poonacha \cite[Sec.~5, Table~11]{Kumaraswamy2018}. We analyze this published ratio set in its entirety, with every entry retained exactly as tabulated. Its recurring use in the literature makes this conventional system a natural object for mathematical study.

Erlich describes the conventional set as a chain of twelve Pythagorean pitches, with five additional major thirds and five minor thirds completing triads on its central notes \cite[Sec.~``History of 22-tone tunings,'' fn.~44]{Erlich1998}. He cites Ramanathan's 1973 account of the \emph{sruti veena} for this construction. On the 48-step circle this construction reveals an exact mirror symmetry exchanging Sa and Pa (Section~\ref{sec:fifth}), which we prove is the only one the system can have (Section~\ref{sec:others}).

\textbf{Earlier claims of symmetry.}
Writers on the shrutis have long sensed a symmetry in the system, but none has shown which symmetry the full system actually has. Sambamurthy speaks of the ``beauty and symmetry'' of the 22-sruti scale, but the structure he describes is ten pairs of twin notes, each pair one comma apart, together with Sa and Pa \cite{Sambamurthy1963,Schweinitz2007}. These are neighboring pitches, not mirror images. Kak observes a symmetry about Ma in the traditional distribution of shruti counts among the seven notes \cite{Kak2001}. That pattern concerns counts, not ratios. Oke goes further: he describes the shrutis as placed at equal ratios from both sides of several spans (Sa--upper Sa, Sa--Pa, Sa--Ma, and Sa--komal Ga) and draws the pairings within each span \cite{Oke}.

Measured by the ratios themselves, every mirror built on Ma fails: the mirror that fixes Ma, the mirror that exchanges Ma with Pa, and the mirror that exchanges Ma with Sa all leave shrutis without exact partners (Sections~\ref{sec:octave}, \ref{sec:fourth}, and~\ref{sec:others}). The most familiar symmetry of all is octave inversion, the Ma--Pa mirror, which pairs each interval with its complement to the upper Sa. It is the inversion taught in every Western theory course, where a fifth inverts to a fourth and a major third to a minor sixth \cite[Ch.~5]{Benson2007}; it is the basic inversion of musical set theory \cite{Forte1973,Lewin1987}; and the Indian tradition uses it to obtain Ma as the fifth inverted from the upper Sa \cite{Sambamurthy1963,Schweinitz2007}. This is the symmetry one would expect the shrutis to have. They do not: octave inversion leaves Ma variants without exact partners, and every failure involves a form of Ma. What has not been shown before is which of these symmetries actually holds for the conventional 22-shruti table. Only the mirror that exchanges Sa and Pa pairs all twenty-two shrutis exactly; the octave and Ma mirrors fail; and no other exact symmetry is possible.

Throughout this paper, the \emph{22-shruti system} refers to this conventional just-intonation table. Alternative numerical reconstructions and the relationship between theoretical ratios and performance intonation are discussed in Refs.~\cite{Thakur2015,Midya2015,JairazbhoyStone1963}.

\subsection{The 48-point octave circle}
The familiar twelve-tone equal-tempered system divides an octave into twelve equal steps. A finer grid is needed to distinguish the twenty-two pitches considered here. In a previous paper \cite{Banerjee48}, we developed a 48-point representation of the octave. It is based on the logarithms of the primes 2, 3, and 5, which occur in many musical frequency ratios.

Throughout, frequencies are measured in units of the tonic, Sa. To construct the circle, we place the tonic at step 0 and divide one complete revolution into 48 equal steps. An octave doubles the frequency and spans 1200 cents, so each of the 48 equal steps spans 25 cents (one quarter of an equal-tempered semitone). The upper tonic returns to the same point on the circle. The three basic interval assignments are:
\begin{center}
\begin{tabular}{lrrr}
\toprule
Interval & Ratio & Steps & Grid interval (cents)\\
\midrule
Octave & $2/1$ & 48 & 1200\\
Pure fifth & $3/2$ & 28 & 700\\
Pure major third & $5/4$ & 15 & 375\\
\bottomrule
\end{tabular}
\end{center}
The exact fifth and major third measure approximately 701.96 and 386.31 cents, respectively. The choice of 48 steps follows from approximations to the prime logarithms in Ref.~\cite{Banerjee48}, not from fitting the shruti ratios. With only the octave and fifth, successive steps of 28 generate the twelve positions spaced four steps apart. Including the major third, at step 15, subdivides this twelve-point grid into 48 positions.

Multiplying frequency ratios corresponds to adding their assigned steps; dividing ratios corresponds to subtracting steps. For example, the pure fourth is the octave divided by the pure fifth, giving
\[
\frac{2}{3/2}=\frac43,\qquad 48-28=20.
\]
Two successive fifths, brought back into the original octave, give the major second:
\[
\frac{(3/2)^2}{2}=\frac98,\qquad 28+28-48=8.
\]
The other ratios are placed in the same way, adding or subtracting 48 steps whenever needed to return to the original octave. This construction assigns all twenty-two shrutis of the conventional system distinct positions, listed in Table~\ref{tab:shruti48}.

\begin{table}[!htbp]
\centering
\caption{The conventional just-intonation
system of twenty-two Hindustani shrutis,
reproduced in full from the published
ratio tables \cite{Loy2006,Thakur2015,Kumaraswamy2018},
together with the positions assigned here on the
48-point octave circle. Each ratio is
measured relative to Sa. The letters
S, R, G, M, P, D, and N denote Sa,
Re, Ga, Ma, Pa, Dha, and Ni.
Subscripts distinguish pitch variants within each note family and follow Thakur's notation \cite{Thakur2015}. Sa ($1$), Shuddha Ma
($4/3$), and Pa ($3/2$) are the three principal
reference notes used in the symmetry analysis.}
\label{tab:shruti48}
\small
\setlength{\tabcolsep}{4pt}
\begin{tabular}{@{}llr@{\qquad}llr@{}}
\toprule
Shruti & Ratio & Step &
Shruti & Ratio & Step\\
\midrule
S (Sa, tonic) & $1$ & 0 &
M$_{21}$ (Tivra Ma) & $45/32$ & 23\\
R$_{11}$ (Komal Re) & $256/243$ & 4 &
M$_{22}$ (Tivra Ma) & $729/512$ & 24\\
R$_{12}$ (Komal Re) & $16/15$ & 5 &
P (Pa, fifth) & $3/2$ & 28\\
R$_{21}$ (Re) & $10/9$ & 7 &
D$_{11}$ (Komal Dha) & $128/81$ & 32\\
R$_{22}$ (Re) & $9/8$ & 8 &
D$_{12}$ (Komal Dha) & $8/5$ & 33\\
G$_{11}$ (Komal Ga) & $32/27$ & 12 &
D$_{21}$ (Dha) & $5/3$ & 35\\
G$_{12}$ (Komal Ga) & $6/5$ & 13 &
D$_{22}$ (Dha) & $27/16$ & 36\\
G$_{21}$ (Ga) & $5/4$ & 15 &
N$_{11}$ (Komal Ni) & $16/9$ & 40\\
G$_{22}$ (Ga) & $81/64$ & 16 &
N$_{12}$ (Komal Ni) & $9/5$ & 41\\
M$_{11}$ (Shuddha Ma) & $4/3$ & 20 &
N$_{21}$ (Ni) & $15/8$ & 43\\
M$_{12}$ (Shuddha Ma) & $27/20$ & 21 &
N$_{22}$ (Ni) & $243/128$ & 44\\
\bottomrule
\end{tabular}
\end{table}
\begin{figure}[!htbp]
\centering
\begin{tikzpicture}[scale=.86]
\def\R{3.15}
\draw[gray!65] (0,0) circle (\R);
\foreach \k in {0,...,47}{\draw[gray!45] ({7.5*\k}:3.09)--({7.5*\k}:3.23);}
\foreach \k in {0,4,5,7,8,12,13,15,16,20,21,23,24,28,32,33,35,36,40,41,43,44}{
\fill[black!80] ({7.5*\k}:\R) circle (2.5pt);
\node[font=\footnotesize\bfseries,inner sep=1pt,fill=white] at ({7.5*\k}:3.78) {\k};}
\foreach \k/\name/\col in {0/Sa/achline,20/Ma/refma,28/Pa/achline}{
\draw[\col,line width=.85pt] ({7.5*\k}:3.29)--({7.5*\k}:4.25);
\node[font=\large\bfseries,text=\col,fill=white,inner sep=1pt] at ({7.5*\k}:4.65) {\name};
\node[font=\footnotesize\bfseries,fill=white,inner sep=1pt] at ({7.5*\k}:3.78) {\k};}
\foreach \k in {0,28}{\filldraw[fill=achf,draw=black,line width=.9pt] ({7.5*\k}:\R) circle (3.8pt);}
\node[align=center,text=gray!75!black] at (0,0) {\large 48 steps per octave\\[3pt] 22 occupied positions};
\end{tikzpicture}
\caption{The conventional twenty-two-shruti system placed on the 48-point octave circle before any reflection is applied. Filled circles mark the ratios listed in Table~\ref{tab:shruti48}; the numbers identify their grid positions. Sa, Ma, and Pa provide the reference points for the three reflections that follow.}
\label{fig:basecircle}
\end{figure}
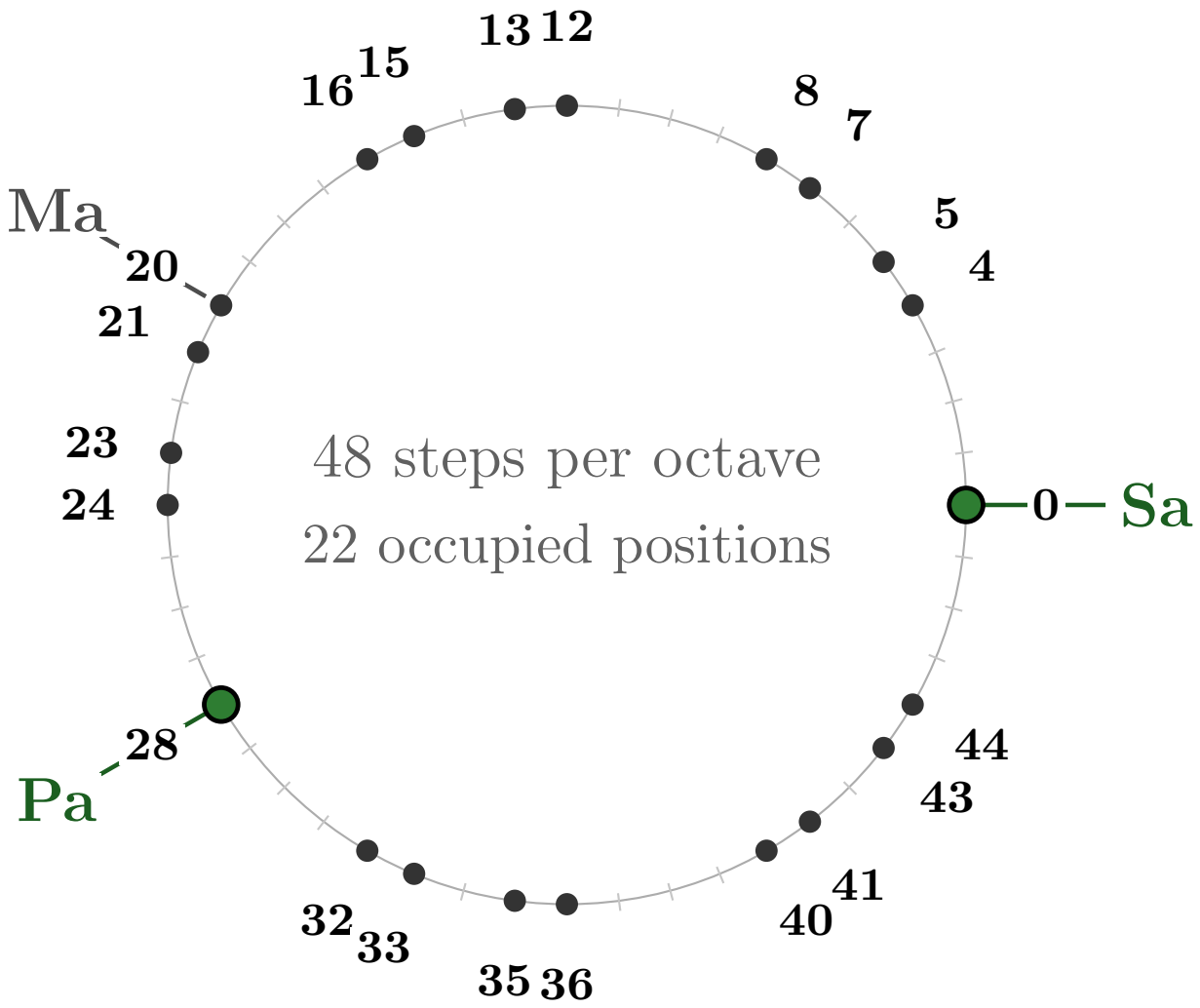

\subsection{Reflection of the shruti collection}
Reflection, known in music theory as inversion \cite{Forte1973,Lewin1987}, can reveal hidden relationships within a collection of pitches. Plotting the shrutis on the 48-step octave circle makes their reflection patterns easier to recognize across the complete collection than in a table of frequency ratios. Sa (the tonic, Do), Ma (the pure fourth, Fa), and Pa (the pure fifth, Sol), at steps 0, 20, and 28, suggest three natural mirrors on the circle. Sa and Pa are traditionally the two immovable notes (\emph{achal swaras}) \cite{NCERTArts}.

A geometric match occurs when a reflected point is also occupied by a shruti. To establish an exact match, we return to the original frequency ratios and check whether their product equals that of the reference notes, allowing for an octave difference. In other words, a reflection exchanging ratios $p$ and $q$ sends a ratio $x$ to $pq/x$, adjusted by an octave if necessary. For the Sa--Pa mirror, $5/4$ goes to $(3/2)/(5/4)=6/5$: the major third goes to the minor third. On the grid, this sends step 15 to $28-15=13$. We first examine the Sa--Pa reflection, which preserves the entire 22-shruti system in both senses.

\newcommand{\ShrutiDiagram}[1]{%
\begin{tikzpicture}[scale=1.0]
  \def\R{3.15}
  \draw[gray!60,line width=.75pt] (0,0) circle (\R);
  \foreach \i in {0,...,47}{%
    \draw[gray!35,line width=.3pt] ({7.5*\i}:\R-.045) -- ({7.5*\i}:\R+.045);
  }
  \foreach \i in {0,4,...,44}{%
    \draw[gray!60,line width=.65pt] ({7.5*\i}:\R-.09) -- ({7.5*\i}:\R+.09);
  }
  \ifnum#1=1
    \draw[blue!60!black,dashed,line width=1.0pt] (-3.40,0)--(3.40,0);
    \foreach \a/\b in {4/44,5/43,7/41,8/40,12/36,13/35,15/33,16/32,20/28}{%
      \draw[gray!65,line width=.75pt] ({7.5*\a}:\R)--({7.5*\b}:\R);
    }
    \foreach \a/\b in {21/27,23/25}{%
      \draw[red!75!black,line width=1.15pt]
        ({7.5*\a}:\R) -- ($({7.5*\a}:\R)!0.5!({7.5*\b}:\R)$);
    }
  \else\ifnum#1=2
    \draw[blue!60!black,dashed,line width=1.0pt] (105:3.53)--(285:3.53);
    \foreach \a/\b in {0/28,4/24,5/23,7/21,8/20,12/16,13/15,32/44,33/43,35/41,36/40}{%
      \draw[gray!65,line width=.75pt] ({7.5*\a}:\R)--({7.5*\b}:\R);
    }
  \else
    \draw[blue!60!black,dashed,line width=1.0pt] (75:3.53)--(255:3.53);
    \foreach \a/\b in {0/20,4/16,5/15,7/13,8/12,28/40,32/36,33/35}{%
      \draw[gray!65,line width=.75pt] ({7.5*\a}:\R)--({7.5*\b}:\R);
    }
    \draw[black!80,dashed,line width=1.25pt] (180:\R)--(330:\R);
    \foreach \a/\b in {21/47,23/45,41/27,43/25}{%
      \draw[red!75!black,line width=1.15pt]
        ({7.5*\a}:\R) -- ($({7.5*\a}:\R)!0.5!({7.5*\b}:\R)$);
    }
  \fi\fi
  \foreach \a in {0,4,5,7,8,12,13,15,16,20,21,23,24,28,32,33,35,36,40,41,43,44}{%
    \fill[black!80] ({7.5*\a}:\R) circle (2.35pt);
    \node[font=\footnotesize\bfseries,fill=white,inner sep=.9pt]
          at ({7.5*\a}:3.78) {\a};
  }
  \foreach \k/\name/\col in {0/Sa/achline,20/Ma/refma,28/Pa/achline}{%
    \draw[\col,line width=.85pt] ({7.5*\k}:3.29)--({7.5*\k}:4.25);
    \node[font=\large\bfseries,text=\col,fill=white,inner sep=1pt]
       at ({7.5*\k}:4.65) {\name};
    \node[font=\footnotesize\bfseries,fill=white,inner sep=.9pt]
       at ({7.5*\k}:3.78) {\k};
  }
  \foreach \k in {0,28}{\filldraw[fill=achf,draw=black,line width=.9pt] ({7.5*\k}:\R) circle (3.7pt);}
  \ifnum#1=1
    \node[font=\scriptsize,text=blue!60!black] at (189:4.3) {$\sqrt2$};
  \else\ifnum#1=2
    \node[font=\scriptsize,text=blue!60!black] at (105:4.38) {$\sqrt{3/2}$};
    \node[font=\scriptsize,text=blue!60!black] at (285:4.25) {$\sqrt3$};
  \else
    \node[font=\scriptsize,text=blue!60!black] at (75:4.38) {$\sqrt{4/3}$};
    \node[font=\scriptsize,text=blue!60!black] at (255:4.38) {$\sqrt{8/3}$};
  \fi\fi
  \ifnum#1=1
    \draw[blue!70!black,line width=1.25pt,fill=achf] (0:\R) circle (4.5pt);
    \draw[black!80,line width=1.25pt,fill=white] (180:\R) circle (4.5pt);
    \foreach \a in {21,23}{\draw[red!75!black,line width=1pt,fill=white] ({7.5*\a}:\R) circle (2.85pt);}
  \else\ifnum#1=2
    \foreach \a in {14,38}{\draw[blue!70!black,line width=1.2pt,fill=white] ({7.5*\a}:\R) ++(0,.10) -- ++(.10,-.10) -- ++(-.10,-.10) -- ++(-.10,.10) -- cycle;}
  \else
    \foreach \a in {10,34}{\draw[blue!70!black,line width=1.2pt,fill=white] ({7.5*\a}:\R) ++(0,.10) -- ++(.10,-.10) -- ++(-.10,-.10) -- ++(-.10,.10) -- cycle;}
    \foreach \a in {21,23,41,43}{\draw[red!75!black,line width=1pt,fill=white] ({7.5*\a}:\R) circle (2.85pt);}
  \fi\fi
\end{tikzpicture}%
}

\section{Sa--Pa Reflection: Perfect-Fifth Complements}\label{sec:fifth}
\begin{figure}[!htbp]
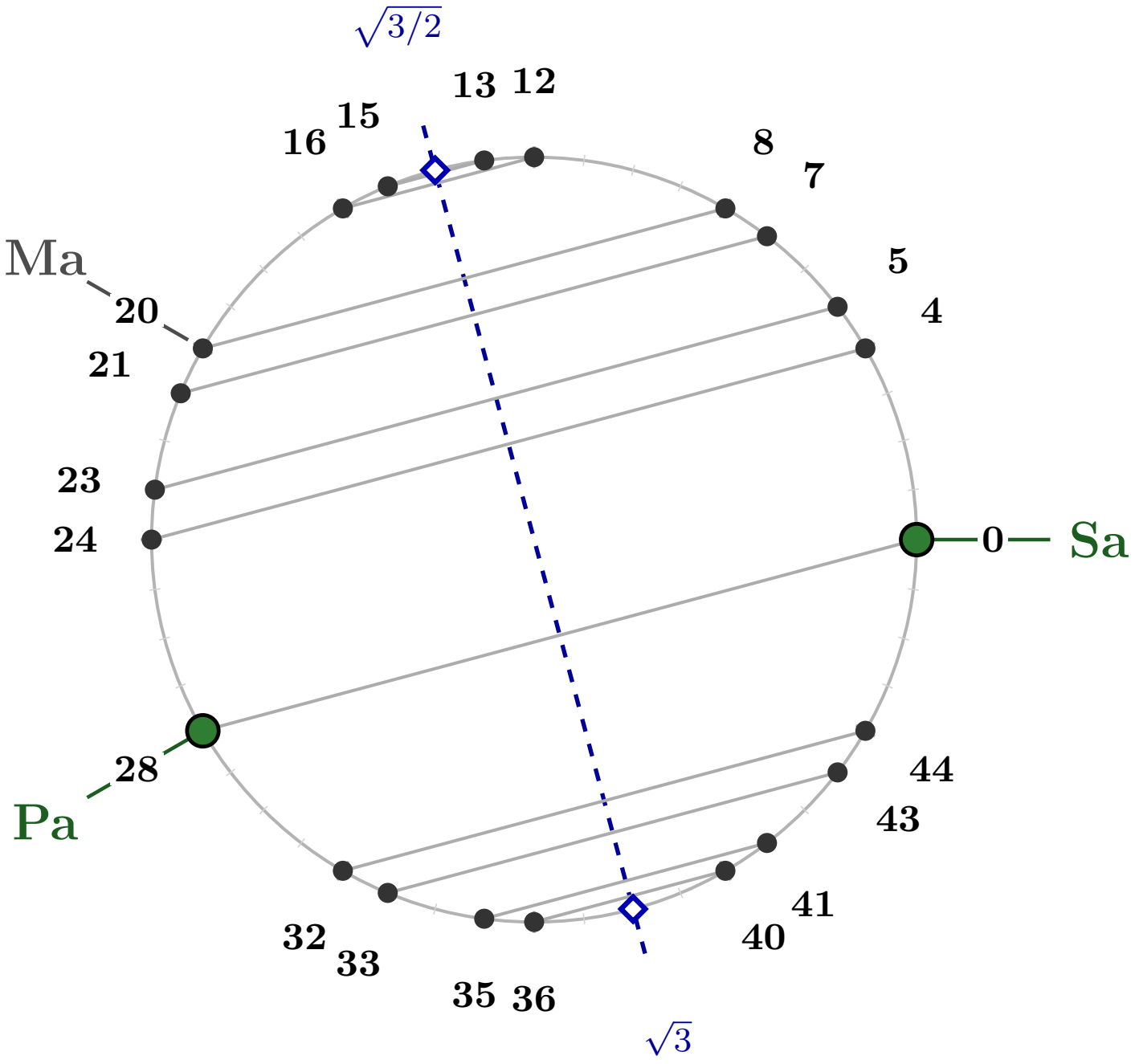

\centering
\ShrutiDiagram{2}
\caption{Sa--Pa reflection. Eleven gray chords join exact pairs; the dashed axis passes through the unoccupied steps 14 and 38 (diamonds), labeled with the ratios a pitch there would need (see text). Sa and Pa, the immovable notes, are green. Step labels refer to Table~\ref{tab:shruti48}; the pairs are listed in Table~\ref{tab:fifth-pairs}.}
\label{fig:fifth}
\end{figure}

Sa and Pa have ratios $1$ and $3/2$. Draw a straight line joining Sa and Pa. The mirror passes through the center of the circle and the midpoint of this chord, at right angles to the chord. For an exact pair, the product of the frequency ratios is $3/2$ on the Sa-to-Pa arc and $3$ on the remaining arc. Figure~\ref{fig:fifth} shows that all 22 shrutis are paired.
\begin{table}[!htbp]\centering
\caption{The eleven exact Sa--Pa pairs. Shruti identifiers and ratios follow Table~\ref{tab:shruti48}.}\label{tab:fifth-pairs}
\small
\begin{tabular}{@{}ccccc@{}}
\toprule
Shruti & Step & Mirror shruti & Step & Product\\
\midrule
S        & 0  & P        & 28 & $3/2$\\
R$_{11}$ & 4  & M$_{22}$ & 24 & $3/2$\\
R$_{12}$ & 5  & M$_{21}$ & 23 & $3/2$\\
R$_{21}$ & 7  & M$_{12}$ & 21 & $3/2$\\
R$_{22}$ & 8  & M$_{11}$ & 20 & $3/2$\\
G$_{11}$ & 12 & G$_{22}$ & 16 & $3/2$\\
G$_{12}$ & 13 & G$_{21}$ & 15 & $3/2$\\
D$_{11}$ & 32 & N$_{22}$ & 44 & $3$\\
D$_{12}$ & 33 & N$_{21}$ & 43 & $3$\\
D$_{21}$ & 35 & N$_{12}$ & 41 & $3$\\
D$_{22}$ & 36 & N$_{11}$ & 40 & $3$\\
\bottomrule
\end{tabular}
\end{table}
Seven pairs have product $3/2$ and four have product $3$. For instance,
\[
\frac{16}{15}\cdot\frac{45}{32}=\frac32,
\qquad \frac85\cdot\frac{15}{8}=3.
\]
The second product is simply an octave above the first. The same
reflection therefore describes both portions of the circle. Every gray
chord in Figure~\ref{fig:fifth} represents an exact frequency relationship,
not merely an agreement between approximate grid positions.

This mirror is familiar in Western music theory. It turns a major triad into a minor one: Sa, Ga, and Pa ($1$, $5/4$, $3/2$) go to Pa, Komal Ga, and Sa ($3/2$, $6/5$, $1$). Thus the frequencies $4:5:6$ become $10:12:15$. Music theorists call this exchange of a major triad with the minor triad on the same root the \emph{parallel} transformation \cite{Cohn1998}. Here the whole collection of twenty-two, not only a
triad, is mapped onto itself.

The shruti ratios also have independent derivations within Western tuning theory. Twelve belong to Pythagorean tuning, generated by pure fifths and octaves \cite[Secs.~5.2--5.3]{Benson2007}. The remaining ten occur as intervals between notes of the just diatonic scale \cite[Sec.~5.5]{Benson2007}. This can be checked from the familiar just major scale,
\[
1,\quad \frac98,\quad \frac54,\quad \frac43,\quad
\frac32,\quad \frac53,\quad \frac{15}{8}:
\]
taking ratios between its notes, with octave repetitions allowed, produces each of the ten non-Pythagorean shruti ratios. Even the less familiar $27/20$ occurs as $(9/4)/(5/3)$. These intervals belong to a documented Western theoretical tradition. Sukljan's study of Zarlino's \emph{Istitutioni harmoniche} (1558) explicitly discusses the ratios $27/20$ and $9/5$, alongside the more familiar thirds, sixths, and other intervals \cite[pp.~10--14]{Sukljan2018}. Here, independence concerns the mathematical derivations: the Western constructions generate these ratios from their own tuning principles, without using the twenty-two-shruti table as an input. Their occurrence in these different theoretical settings provides further motivation for studying the organization of the complete shruti system.

\textbf{Why every shruti finds its partner.}
Think of the shrutis as a row of twelve notes, each a pure fifth above the last, plus five notes a major third and five a minor third above the middle of the row. The row is centered exactly halfway between Sa and Pa. The mirror flips the row end to end and swaps the major thirds with the minor thirds. In symbols, the reason is clearest in the fifth-chain-and-triad form of the system \cite[Table~3]{Erlich1998}. For a positive ratio $x$, let $[x]$ denote the octave-equivalent ratio in $[1,2)$: divide or multiply by 2 until the ratio lies between 1 and 2; for example, $[3]=3/2$. The twelve Pythagorean pitches are
\[
p_j=\left[\left(\frac32\right)^j\right],
\qquad -5\leq j\leq 6.
\]
The five fifths between the six central pitches $p_{-2},\ldots,p_3$ support five major and five minor triads. Their thirds supply the other ten pitches:
\[
u_j=\left[\frac54\left(\frac32\right)^j\right],
\qquad
v_j=\left[\frac65\left(\frac32\right)^j\right],
\qquad -2\leq j\leq 2.
\]
Together these three families give exactly the ratios in Table~\ref{tab:shruti48}.

The Sa--Pa reflection is $J(x)=[(3/2)/x]$. Direct calculation gives
\[
J(p_j)=p_{1-j},\qquad
J(u_j)=v_{-j},\qquad
J(v_j)=u_{-j}.
\]
Both substitutions preserve the respective index ranges, so $J$ maps the Pythagorean chain onto itself and exchanges the major- and minor-third families. The chain of fifths is centered exactly halfway between Sa and Pa, and the major and minor thirds are mirror images of each other across that center.

\textbf{The endpoints of the reflection axis.}
The dashed line meets the circle at steps 14 and 38, marked by diamonds
and labeled $\sqrt{3/2}$ and $\sqrt3$ in Figure~\ref{fig:fifth}. The
labels come from a simple argument.
At the first endpoint a pitch would be its own fifth complement, so
its ratio $x$ would satisfy
\[
x^2=\frac32,\qquad x=\sqrt{\frac32}.
\]
At the other endpoint the product must be $3$, giving
\[
x^2=3,\qquad x=\sqrt3.
\]
These ratios are irrational, whereas all 22 ratios in our table are
rational. Neither endpoint can therefore be an exact fixed pitch in
this collection. The square roots arise naturally from the geometry
of the pure fifth. The exact ratios lie close to the indicated grid
positions; the diamonds represent positions on the grid, not additional
shrutis.

Thus all 22 shrutis have distinct, exact reflection partners. This is the central result of the paper. Section~\ref{sec:others} explains exact uniqueness by a general argument for rational pitches and compares all mirrors of the approximate grid. Before that comparison, we examine the two other mirrors suggested by Sa, Ma, and Pa, each with its own musical meaning.

\section{Ma--Pa Reflection: Octave Complements}\label{sec:octave}
A familiar mirror in music is the diameter through Sa. It pairs
each interval above Sa with the interval that completes it to the upper
Sa: a fifth with a fourth, a major third with a minor sixth, and so on.
This is the inversion of intervals taught in Western music theory, and
it treats lower and upper Sa as the two ends of the octave. It also
exchanges Ma and Pa, which form a pure fourth and fifth with Sa. One might expect this familiar reflection to pair all 22 shrutis---but it does not.

\begin{figure}[!htbp]
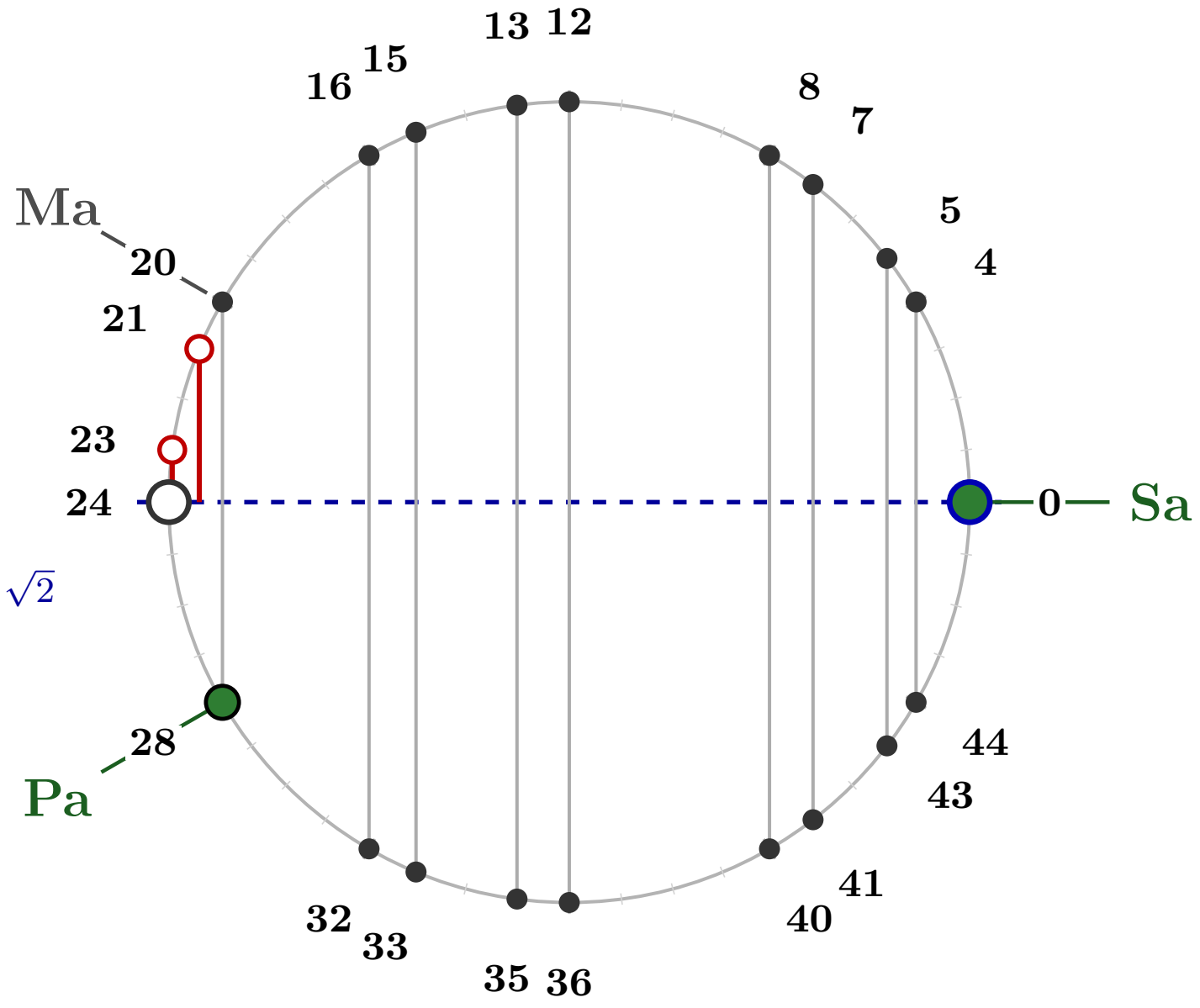

\centering
\ShrutiDiagram{1}
\caption{Ma--Pa reflection. Gray chords join exact pairs; red half-chords identify unmatched shrutis. Sa (blue ring) pairs exactly with upper Sa; step 24 (open black ring) lies on the mirror, near $\sqrt2$, but is not exactly its own octave complement. See Tables~\ref{tab:shruti48} and \ref{tab:octave-pairs}.}
\label{fig:octave}
\end{figure}

Ma and Pa have ratios $4/3$ and $3/2$, whose product is $2$. Their mirror is the horizontal diameter through Sa. Pa and Ma exchange places, and the steps of each reflected pair add to 48. Exact octave complements multiply to $2$. Figure~\ref{fig:octave} shows nine exact pairs, two shrutis on the mirror itself (only one of them exact) and two unmatched shrutis.
\begin{table}[!htbp]
\centering
\caption{All 22 shrutis under the horizontal Ma--Pa reflection.
$C=3^{12}/2^{19}$ is the Pythagorean comma. The stated empty step
is the location of the missing mirror partner; a dash means no product.
Sa is paired with itself on the circle; its octave-complement product
uses the upper tonic, which is not an additional shruti.}
\label{tab:octave-pairs}
\small
\renewcommand{\arraystretch}{1.12}
\setlength{\tabcolsep}{6pt}
\begin{tabular}{@{}ccccc@{}}
\toprule
Shruti & Step & Reflected shruti & Step & Product\\
\midrule
\multicolumn{5}{c}{\emph{Nine exact octave-complement pairs (18 shrutis)}}\\
\midrule
R$_{11}$ & 4  & N$_{22}$ & 44 & $2$\\
R$_{12}$ & 5  & N$_{21}$ & 43 & $2$\\
R$_{21}$ & 7  & N$_{12}$ & 41 & $2$\\
R$_{22}$ & 8  & N$_{11}$ & 40 & $2$\\
G$_{11}$ & 12 & D$_{22}$ & 36 & $2$\\
G$_{12}$ & 13 & D$_{21}$ & 35 & $2$\\
G$_{21}$ & 15 & D$_{12}$ & 33 & $2$\\
G$_{22}$ & 16 & D$_{11}$ & 32 & $2$\\
M$_{11}$ & 20 & P        & 28 & $2$\\
\midrule
\multicolumn{5}{c}{\emph{Two shrutis on the mirror}}\\
\midrule
S (Sa) & 0 & Self & 0 & $2$\\
M$_{22}$ & 24 & Self & 24 & $2C$\\
\midrule
\multicolumn{5}{c}{\emph{Two shrutis without mirror partners}}\\
\midrule
M$_{12}$ & 21 & None & 27 (empty) & ---\\
M$_{21}$ & 23 & None & 25 (empty) & ---\\
\bottomrule
\end{tabular}
\end{table}
\textbf{The endpoints of the reflection axis.}
The lower and upper Sa occupy the same point on the circle and satisfy
\[
1\cdot2=2.
\]
At the opposite end of the diameter (labeled in Figure~\ref{fig:octave}), an exact self-complementary pitch
would satisfy $x^2=2$, giving the ratio $\sqrt{2}$. Step 24 is occupied,
however, by the Tivra Ma variant $\mathrm{M}_{22}=729/512$. Its product with itself is
\[
\left(\frac{729}{512}\right)^2=2C,
\qquad C=\frac{3^{12}}{2^{19}},
\]
where $C$ is the Pythagorean comma, the small gap by which twelve pure fifths overshoot seven octaves (approximately 23.46 cents). Equivalently,
\[
\frac{729}{512}=\sqrt{2}\sqrt{C}.
\]
The shruti is therefore half a comma (about 11.73 cents) above the
exact half-octave pitch. The open black circle in Figure~\ref{fig:octave}
marks this occupied position: on the grid it lies on the mirror,
but its exact ratio is not its own octave complement.

The red half-chords identify the two Ma variants at steps 21 and 23, whose reflected positions 27 and 25 are empty. Their required octave complements are $2/(27/20)=40/27$ and $2/(45/32)=64/45$, respectively. In particular, $40/27=(3/2)/(81/80)$ is Pa lowered by a syntonic comma, the gap between the Pythagorean and the pure major third. Thus 20 shrutis match
on the circle, but only 19 match exactly, counting Sa once. In contrast
to the Sa--Pa reflection, the familiar octave-complement relation does
not preserve the entire collection. It comes close, and every failure
involves a form of Ma.

A related difficulty occurs in Western just intonation \cite{Baez2026}.
In any twelve-note scale that is unchanged by octave inversion, the note opposite Sa would have to be its own complement, $\sqrt2$, which no fraction can equal.
In our collection, the Shuddha Ma variant $\mathrm{M}_{12}=27/20$ and the Tivra Ma variant $\mathrm{M}_{21}$ have no reflected partners on the grid. The other Tivra Ma variant, $\mathrm{M}_{22}$, is fixed on the grid but fails the exact octave-complement test.

\section{Sa--Ma Reflection: Perfect-Fourth Complements}\label{sec:fourth}
\begin{figure}[!htbp]
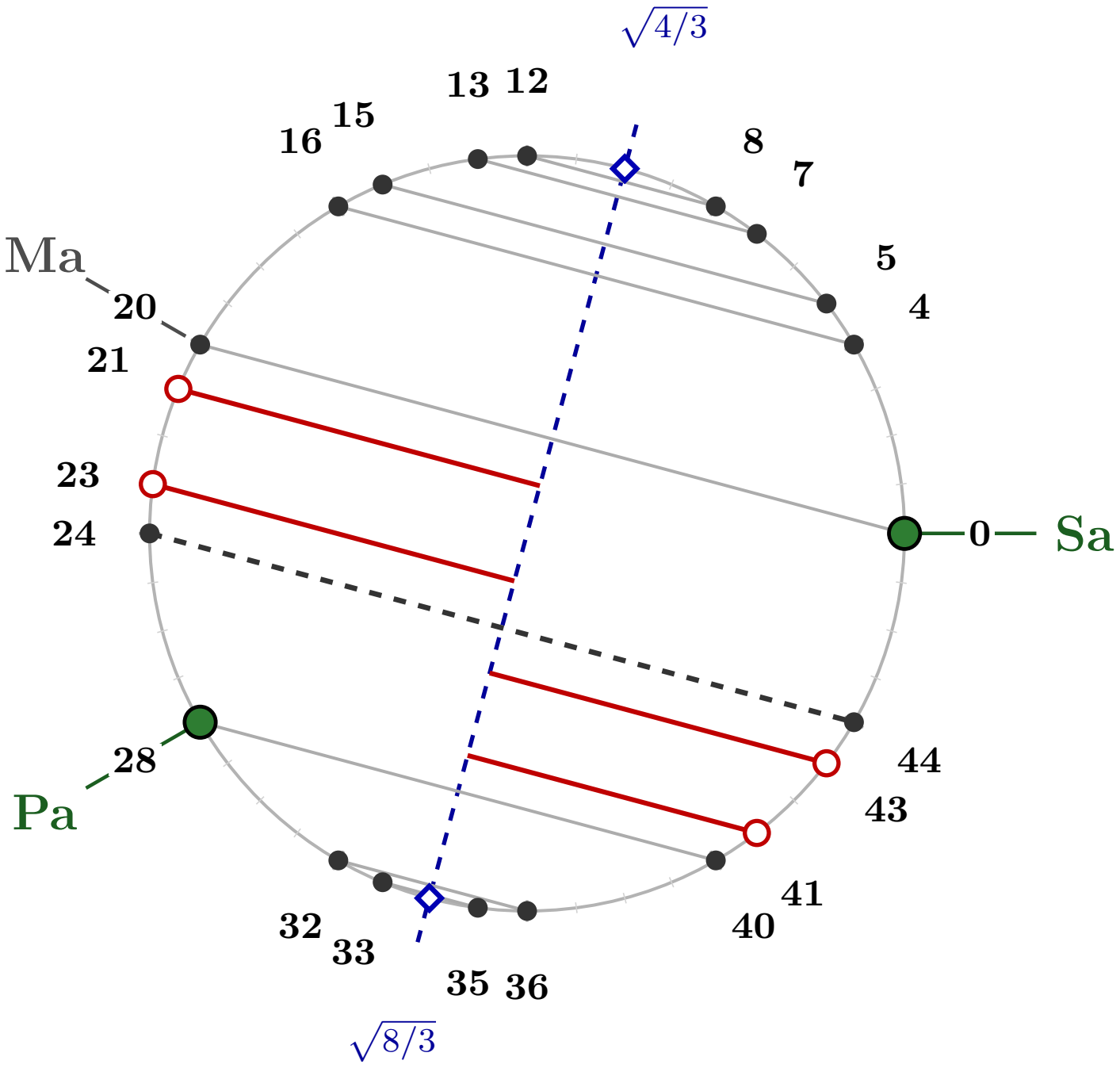

\centering
\ShrutiDiagram{3}
\caption{Sa--Ma reflection. Gray chords are exact pairs, the black dashed chord joins a pair that misses by a comma, and red half-chords denote unmatched shrutis. Diamonds mark the unoccupied axis endpoints, near $\sqrt{4/3}$ and $\sqrt{8/3}$. See Tables~\ref{tab:shruti48} and \ref{tab:fourth-pairs}.}
\label{fig:fourth}
\end{figure}

Sa and Ma have ratios $1$ and $4/3$. The mirror is perpendicular to the chord joining Sa and Ma and passes through its midpoint. Exact pairs have frequency products $4/3$ or $8/3$, depending on which portion of the octave they occupy. Since Ma is the octave complement of Pa, one might expect this mirror to behave like the Sa--Pa reflection---but it does not (Figure~\ref{fig:fourth}).
\begin{table}[!htbp]
\centering
\caption{All 22 shrutis under the Sa--Ma reflection. One pair
matches on the grid but misses the exact product by a comma. Empty steps indicate the missing mirror positions.}
\label{tab:fourth-pairs}
\small
\renewcommand{\arraystretch}{1.12}
\setlength{\tabcolsep}{6pt}
\begin{tabular}{@{}ccccc@{}}
\toprule
Shruti & Step & Reflected shruti & Step & Product\\
\midrule
\multicolumn{5}{c}{\emph{Eight exact pairs (16 shrutis)}}\\
\midrule
S        & 0  & M$_{11}$ & 20 & $4/3$\\
R$_{11}$ & 4  & G$_{22}$ & 16 & $4/3$\\
R$_{12}$ & 5  & G$_{21}$ & 15 & $4/3$\\
R$_{21}$ & 7  & G$_{12}$ & 13 & $4/3$\\
R$_{22}$ & 8  & G$_{11}$ & 12 & $4/3$\\
P        & 28 & N$_{11}$ & 40 & $8/3$\\
D$_{11}$ & 32 & D$_{22}$ & 36 & $8/3$\\
D$_{12}$ & 33 & D$_{21}$ & 35 & $8/3$\\
\midrule
\multicolumn{5}{c}{\emph{One pair that misses by a comma (2 shrutis)}}\\
\midrule
M$_{22}$ & 24 & N$_{22}$ & 44 & $(8/3)C$\\
\midrule
\multicolumn{5}{c}{\emph{Four shrutis without mirror partners}}\\
\midrule
M$_{12}$ & 21 & None & 47 (empty) & ---\\
M$_{21}$ & 23 & None & 45 (empty) & ---\\
N$_{12}$ & 41 & None & 27 (empty) & ---\\
N$_{21}$ & 43 & None & 25 (empty) & ---\\
\bottomrule
\end{tabular}
\end{table}
Eight pairs have exact products. The black dashed chord in Figure~\ref{fig:fourth}
connects the geometrically matched shrutis $\mathrm{M}_{22}$ and $\mathrm{N}_{22}$ at steps
24 and 44. Their product differs from the expected value by one
Pythagorean comma:
\[
\frac{729}{512}\cdot\frac{243}{128}=\frac83 C.
\]
For an exact match with $729/512$, the required ratio would instead be
$4096/2187$. The two ratios occupy the same grid position under our
interval assignments, illustrating why the exact products must be checked
separately from the diagram.

\textbf{The endpoints of the reflection axis.}
The diamonds at steps 10 and 34 mark the unoccupied ends of the mirror,
labeled in Figure~\ref{fig:fourth}.
An exact pitch at either end would have to be its own fourth complement,
with its square equal to $4/3$ or $8/3$. The corresponding ratios are
\[
\sqrt{\frac43}\qquad\text{and}\qquad\sqrt{\frac83}.
\]
As in the Sa--Pa reflection, both ratios are irrational and neither
belongs to the conventional rational shruti system.

Four shrutis, all belonging to the Ma and Ni families, have no partner
on the circle. In total, 18 shrutis match on the grid and 16 match exactly.

\section{The Only Exact Symmetry}\label{sec:others}
The Sa--Pa mirror holds all 22 shrutis. This section proves that no other symmetry can, and then compares every mirror and every rotation of the circle, shruti by shruti.

\subsection{The uniqueness theorem}

\begin{theorem}\label{thm:unique}
A nonempty finite collection of positive rational pitches, considered modulo octaves, has no nontrivial rotational symmetry and at most one reflection symmetry. In particular, the Sa--Pa reflection is the only nonidentity exact symmetry of the 22 shrutis.
\end{theorem}

\begin{proof}
Suppose a rotation preserves the collection by multiplying every frequency by a factor $r>0$, with octave adjustment. Since it sends a rational pitch to another rational pitch, $r$ is rational. Repeated application returns a pitch to itself after some positive number $n$ of rotations, so
\[
r^n=2^k
\]
for an integer $k$. Unique prime factorization forces $r$ to be an integer power of $2$, which is the identity modulo octaves. A reflection sends $x$ to $c/x$ for a fixed rational $c$. Two distinct reflections, with constants $c_1$ and $c_2$, compose to the rotation $x\mapsto (c_1/c_2)\,x$, which is nontrivial; this is impossible by the first part. So there is at most one exact reflection, and Section~\ref{sec:fifth} shows that the Sa--Pa reflection is one.
\end{proof}

Here notes an octave apart count as the same, and a rotation means shifting every note by the same interval, which musicians call transposition. In words: once one exact mirror is found, no search is needed to know it is the only one. The theorem uses nothing but unique prime factorization, and it holds for any finite set of rational pitches.

\subsection{Every mirror and every rotation, compared}
The grid may admit additional geometric matches because distinct exact intervals can receive the same step assignment. We therefore compare all its reflections and rotations separately. A complete symmetry must send Sa to another occupied position, so its rotation or reflection parameter is an integer step. A mirror can be placed on the 48-point circle in 48 ways so that grid points land on grid points: 24 mirrors pass through two opposite grid points, and 24 pass midway between neighboring points.

To compare mirrors, reflect the circle and count how many occupied positions land on occupied positions. A matched pair contributes two shrutis; a note that reflects onto itself contributes one. Formally, let $A$ be the set of the 22 occupied grid positions listed in
Table~\ref{tab:shruti48}, and let $m$ be the grid position to which Sa
(step 0) is reflected. If $k$ denotes any occupied grid position, the reflection sends it to
$(m-k)\bmod 48$.
The number of geometric matches is
\begin{equation}
N(m)=|A\cap(m-A)|,\qquad m=0,1,\ldots,47,
\end{equation}
where $m-A=\{(m-k)\bmod 48:k\in A\}$ is the reflected set. Thus, $N(m)$ counts the grid positions occupied both
before and after reflection. An occupied point on the mirror itself counts once. A complete reflection
therefore has $N(m)=22$.
For example, a mirror exchanging Sa with step 28 is the Sa--Pa mirror;
one exchanging Sa with step 20 is the Sa--Ma mirror. The same procedure
can be used even when the reflected position of Sa is empty.

Table~\ref{tab:all-axis-counts} brings together the three principal reflections and the two other axes with the highest counts. For
these five mirrors we also check the frequency products, allowing for
an octave difference where needed.

\begin{table}[!htbp]\centering
\caption{The five strongest geometric reflections. The second column identifies the grid position to which Sa is reflected. Exact matches count individual shrutis; the last column gives them as a percentage of all 22.}\label{tab:all-axis-counts}
\begin{tabular}{lrrrr}\toprule
Reflection & Sa to & Grid matches & Exact matches & Exact \%\\\midrule
Sa--Pa &28&22&22&100\%\\
Ma--Pa (diameter through Sa)&0&20&19&86\%\\
Diameter through Pa&8&20&19&86\%\\
Sa--Ma&20&18&16&73\%\\
Sa--Dha ($27/16$)&36&18&16&73\%\\\bottomrule\end{tabular}
\end{table}

\textbf{Diameter through Pa.} Exact reflected pairs require a frequency product of $9/8$ or $9/4$, allowing for an octave difference. The mirror fixes Pa at step 28 and also fixes step 4, occupied by $\mathrm{R}_{11}=256/243$. Pa satisfies the required product exactly, since $(3/2)^2=9/4$. At the opposite end, an exact fixed pitch would satisfy $x^2=9/8$, but $(256/243)^2=(9/8)/C$. Thus this reflection, like the diameter through Sa, has 20 geometric matches but only 19 exact matches.

The identical matching counts for the diameter reflections through Sa
and Pa are no coincidence: the complete Sa--Pa reflection maps the
collection onto itself and exchanges the two diameter axes. More
generally, it takes the mirror sending Sa to step $m$ into the mirror
sending Sa to step $8-m$ (adding or subtracting 48 steps as needed).
Such corresponding mirrors have identical geometric and exact matching
counts: the complete Sa--Pa reflection preserves both grid matches and
exact frequency relationships under this change of mirror. The mirrors
sending Sa to steps 4 and 28 are the only ones that the Sa--Pa reflection
carries into themselves.

\textbf{Sa--Dha reflection.} The Sa--Ma mirror and the mirror exchanging
Sa with $\mathrm{D}_{22}=27/16$ (step 36) form another such pair. Both have 18
geometric and 16 exact matches. Even their near-miss pairs
correspond: the Sa--Ma pair $\mathrm{M}_{22}$--$\mathrm{N}_{22}$ (steps 24 and 44)
is carried into steps 4 and 32, whose product is $(27/16)/C$ rather
than $27/16$. Choosing the other Dha variant $\mathrm{D}_{21}=5/3$ at step 35
yields only 10 geometric matches. These counts distinguish the two Dha variants geometrically
within the conventional system.

The remaining 43 axes have at most 16 geometric matches. So that readers can
check the full comparison, Table~\ref{tab:count-all} lists how many
mirrors give each number of matches.

\begin{table}[!htbp]\centering
\caption{Number of grid matches for all 48 mirrors.}\label{tab:count-all}
\begin{tabular}{lrrrrrrrrrr}\toprule
Matches &3&4&5&10&12&14&16&18&20&22\\
Number of axes &4&2&6&24&3&2&2&2&2&1\\\bottomrule
\end{tabular}
\end{table}

Only the matching counts 12 and 22 occur an odd number of times,
because the mirrors sending Sa to steps 4 and 28, respectively,
are carried into themselves. Only one mirror matches
every shruti: the Sa--Pa reflection, at 100\%. The typical mirror on the circle matches 10 of the 22 positions, about 45\%.

Finally, we examined all 47 nontrivial rotations of the 48-point circle.
A rotation by $m$ steps sends step $k$ to $m+k$ modulo 48. Its number of
geometric matches is
\begin{equation}
R(m)=|A\cap(m+A)|,\qquad m=1,2,\ldots,47,
\end{equation}
where $m+A=\{(m+k)\bmod 48:k\in A\}$ is the rotated set.
Thus, $R(m)$ counts the grid positions occupied both before and after
rotation.  None of the nontrivial rotations preserves all occupied grid positions. The best rotational matches correspond to the pure fourth and pure fifth, each yielding 20 geometric matches and 19 exact matches. Thus the Sa--Pa reflection is the only nonidentity symmetry of the occupied grid positions. In this case the approximation introduces no additional complete geometric symmetry.

\section{Conclusions}

The complete Sa--Pa reflection does not depend on the grid. Placed at their exact positions on the circle, the shrutis form the same eleven reflection pairs, and the products in Table~\ref{tab:fifth-pairs} are exact. The grid identifies pitches that differ by a Pythagorean comma, since it treats twelve pure fifths as seven octaves ($12\times28=7\times48$). In the five comparisons in Table~\ref{tab:all-axis-counts}, each grid match that fails the exact frequency-product test differs by exactly one such comma.\footnote{A ratio $2^a3^b5^c$ maps to step zero only if $28b+15c\equiv0\pmod{48}$, which forces $c$ to be divisible by $4$. The target products for these five mirrors involve only $2$ and $3$, while a product of two tabulated pitches has $|c|\leq2$, so $c=0$. The same congruence then makes $b$ divisible by $12$. Up to octave factors, a hidden discrepancy in these comparisons must therefore be a power of $C=3^{12}/2^{19}$. Direct evaluation gives $C$ or $C^{-1}$ in every inexact case.}

The two ingredients of this investigation have quite different origins. The twenty-two-shruti framework has evolved through centuries of musical practice and theoretical inquiry. The conventional just-intonation ratios studied here were tabulated in the literature well before this investigation \cite{Loy2006,Thakur2015,Kumaraswamy2018}. The 48-point circle is constructed by approximating the natural logarithms of the primes 2, 3, and 5 by rational multiples of $\pi$, as developed in Ref.~\cite{Banerjee48}:
\[
\ln 2\approx\frac{2\pi}{9},\qquad
\ln 3\approx\frac{19\pi}{54},\qquad
\ln 5\approx\frac{37\pi}{72}.
\]
No shruti ratios or tuning data enter these approximations. Expressing the approximations in units of $\pi/216$ gives the integer weights 48, 76, and 111, respectively, from which the octave, fifth, and major-third assignments follow.

A system handed down through centuries of teaching and performance, and a grid derived from prime logarithms with no musical input, meet in a single exact symmetry. The twenty-two shrutis are organized around the axis between Sa and Pa, the two notes the tradition never alters. No other mirror and no rotation does the same, and for exact rational pitches no other can. The question of which symmetry the 22 shrutis possess is therefore settled: not the octave inversion, not a mirror built on Ma, but the mirror that exchanges Sa and Pa, and only that one. The same circle now provides a framework for testing other shruti realizations.

\section*{Acknowledgments}
AI tools (ChatGPT, Claude, and Gemini) were used for editing, LaTeX formatting, and checking calculations.

\end{document}